\documentclass[11pt,reqno]{amsart}

\usepackage{amsmath}
\usepackage[T1]{fontenc}
\usepackage{lmodern,mathtools,amssymb,microtype}
\usepackage[letterpaper,margin=1.07in,top=1.02in,bottom=1.02in]{geometry}
\usepackage[hidelinks]{hyperref}
\usepackage{xcolor}
\hypersetup{pdftitle={Positive power concavity of the Dirichlet ground state on convex domains},pdfauthor={Malik Tuerkoen and Zhiqin Lu}}
\newtheorem{theorem}{Theorem}[section]
\newtheorem{lemma}[theorem]{Lemma}
\newtheorem{prop}[theorem]{Proposition}
\newtheorem{corollary}[theorem]{Corollary}
\DeclareMathOperator{\tr}{tr}
\DeclareMathOperator{\diam}{diam}
\newcommand{\R}{\mathbb R}
\newcommand{\ip}[2]{\langle #1,#2\rangle}
\newcommand{\Hess}{\nabla^2}

\title[Power concavity of the Dirichlet ground state]{Positive power concavity of the Dirichlet ground state on convex domains}
\author{Zhiqin Lu}
\address[Zhiqin Lu]{University of California, Irvine, CA 92697}
\email{zlu@uci.edu}

\author{Malik Tuerkoen}
\address[Malik Tuerkoen]{University of California, Irvine, CA 92697}
\email{malikxt@googlemail.com}

\date{\today}
\begin{document}
\begin{abstract}
Let $u$ be the positive first Dirichlet eigenfunction of the Laplacian on a bounded convex domain of diameter $D$ in $\R^n$, with first eigenvalue $\lambda$. We prove that $u^p$ is concave for $0<p\le c_0/(\lambda D^2)$, with an explicit dimensionless constant $c_0$.  We also characterize power concavity of positive harmonic functions vanishing continuously on the boundary of proper unbounded convex domains: such a function is power-concave if and only if the recession cone of the domain has nonempty interior.

\end{abstract}
\maketitle

\section{Introduction}

Let $\Omega\subset\R^n$ be a bounded open convex set with nonempty interior. Let $u$ be the first Dirichlet eigenfunction on $\Omega,$ i.e., let $u$ solve
\begin{equation}\label{e:ground}
 -\Delta u=\lambda u\quad\text{in }\Omega,\qquad
 u>0\quad\text{in }\Omega,\qquad u|_{\partial\Omega}=0,
\end{equation}
where $\lambda=\lambda_1(\Omega)$ is the first Dirichlet eigenvalue. In this article, we study the concavity properties of solutions to the problem \eqref{e:ground}. The study of concavity of solutions of elliptic equations has a rich history and an active subject of research, see e.g. \cite{korevaar1983convex, kennington1985power,kawohl2006rearrangements,caffarelli2007constant,ishige2020logconcavity,langford2021concavity,CrastaFragala2021, chau2023concavity, aryan2024concavity}. By a well-known result of Brascamp and Lieb, proved in 1976, we know that $\log u$ is concave \cite{BL}. Here, the convexity of $\Omega$ is crucial as otherwise this is not true, as can be easily seen by looking at the level sets of $u$ near $\partial \Omega.$ While log-concavity is known to be the optimal concavity condition among \emph{all} convex domains, 
 explicit calculations for simple convex domains  suggest that the first eigenfunction is actually \emph{power concavity}. For instance, Lindqvist~\cite{Lind} computed this on a ball. Further, {Ishige, Salani, and Takatsu \cite{IST} established power concavity of the first Dirichlet eigenfunction on a class of rotationally symmetric geodesic balls of Riemannian manifolds, including balls in hyperbolic space.} 
 Along this direction, some weaker versions of power concavity have been proved for general convex domains in Euclidean space.
Ishige, Salani, and Takatsu~\cite[Theorems~3.1--3.2]{IST}
proved that the Dirichlet heat flow on convex domains preserves
$1/2$-logconcavity and that this is the strongest preserved
property in their class of $F$-concavities. They conjectured
that the first Dirichlet eigenfunction on a bounded convex
domain is also $1/2$-logconcave. Crasta and Fragal\`a \cite{CF} proved that
$-\sqrt{-\log(\kappa u)}$ is concave for a specified range of small $\kappa>0$. Qin, Sun and Wang \cite{QSW} obtained the corresponding statement for $-(-\log(\kappa u))^\alpha$, $0<\alpha\le 1/2$, for both the Laplacian and the Ornstein--Uhlenbeck operator.

In this article,   we show that for any convex domain $\Omega$ in Euclidean space, the first Dirichlet eigenfunction is power concave, where the positive concavity exponent depends explicitly on  $\lambda D^2$, where $D=\diam\Omega$.

\begin{theorem}\label{t:main}
Let $\Omega\subset\R^n$ be a bounded convex domain, and let $u$ be as in \eqref{e:ground}. Then $u^p$ is concave on $\overline\Omega$ whenever
\begin{equation}\label{e:main}
 0<p\le \frac{c_0}{\lambda D^2},
 \qquad\text{where}\quad
 c_0=\frac{1}{3+4/\pi^2}\approx0.294 .
\end{equation}
\end{theorem}
\vspace{.1in}

The dependency of a power concavity exponent on $\lambda$ (or $D$) alone is not sufficient. For simplicity, take $n=2$ and let $\Omega_{\theta,\eta}$
be the circular sector of radius $\eta$ and opening angle
$\theta\in(0,\pi)$.
 
We write this domain in polar coordinates as follows, 
\begin{align*}
    \Omega_{\theta, \eta}  = \{ (r, \phi)\in (0,\eta) \times (0,\theta)  \}.
\end{align*}
By separation of variables, we obtain an explicit formula for the first Dirichlet eigenfunction and find that near the corner $r = 0$, the following asymptotics
\[u(r,\theta/2)\sim C r^{\pi/\theta} \quad \text{as } r \to 0^+,\]
independently of $\eta.$

Concavity of $u^p$ requires \begin{align}
    \label{e:power1}p\le\frac{\theta}{\pi}.
\end{align}  Fix the radius
$\eta$ and let $\theta\to 0$, we see from \eqref{e:power1} that there is no power concavity in the limit.
Note that $0<\theta\le\pi/3$, the diameter is $D=\eta$, 
Thus the admissible exponents tend to zero among sectors
of the same diameter. In particular, the diameter alone cannot
give a bound on power concavity exponent, hence the dependence on an additional geometric quantity is necessary.

Similarly, one can see that the dependency on $\lambda$ alone is not sufficient. In fact, if we shrink $\theta \to 0$ and simultaneously let $\eta \to \infty$ in such a way that $\lambda(\Omega_{\theta, \eta})$ is constant. Then, from \eqref{e:power1} one sees that there is no power concavity in the limit. Hence, dependence on $\lambda$ alone is not sufficient for a power concavity exponent.

The above example also shows that there is no uniform exponent that works for every bounded convex domain. Instead, one needs a power concavity exponent depending on geometric quantities. Theorem \ref{t:main} provides this geometric quantity.

Next, we show how Theorem \ref{t:main} can be applied to infer power concavity of positive harmonic functions in unbounded convex domains that vanish on the boundary. 
In the theorem below, let $\Omega\subsetneq\R^n$ be an unbounded open convex domain. Its recession cone is the closed convex cone defined by
\[
 K=\{\xi\in\R^n:x+t\xi\in\overline\Omega\text{ for all }x\in\overline\Omega,\ t\ge0\}.
\]
We call $K$ non-collapsing if $\operatorname{int}_{\R^n}K\ne\varnothing$, or equivalently if $K$ is not contained in a hyperplane through the origin. Otherwise it is collapsing.
\begin{theorem}\label{t:harmonic}
Let $\Omega$ be as above. If $K$ is non-collapsing, there exists a positive harmonic function $u\in C^2(\Omega)\cap C(\overline\Omega)$ vanishing on $\partial\Omega$, unique up to multiplication by a positive constant. Every such function is power-concave. More precisely, if $B_\delta(e)\subset K$ for a unit vector $e$ and $0<\delta\le1$, then $u^p$ is concave for
\[
 0<p\le \frac{c_0\delta^2}{16\lambda_1(B_1)},
\]
where $c_0$ is the same constant as in Theorem \ref{t:main}.
If $K$ is collapsing, no positive harmonic function vanishing continuously on $\partial\Omega$ is power-concave.
\end{theorem}

The key observation of the proof of Theorem~\ref{t:main} is a inverse-Hessian estimate of $\varphi$, where \[\varphi=-\log u.\]
In fact, we define an auxillary function $Q$ as follows
\begin{equation}\label{e:notation}
 H=\Hess\varphi,\qquad
 g=\nabla\varphi,\qquad Q=\ip{H^{-1}g}{g},
\end{equation}
and derive a differential inequality for it, namely that \[LQ \geq -6\lambda,\]
where 
 \[L=\Delta-2g\cdot\nabla.\] 
We can then apply a weak maximum principle and obtain a bound on $Q.$
 
The two-point estimate of Andrews and Clutterbuck \cite[Theorem~1.5]{AC} gives a strictly positive lower bound $\pi^2/D^2$ for the Hessian of $\varphi$.
Combining this with the previously obtained bound of $Q$, we obtain 
 \[
 Q\leq \frac 1p
 \]
which is equivalent to the concavity of $u^p$. We provide the proof of Theorem \ref{t:main} in Section \ref{s:inverse}.

In Section~\ref{s:harmonic}, we establish a necessary and sufficient geometric condition for the power concavity of positive harmonic functions vanishing continuously on the boundary of unbounded convex domains in Euclidean space. The key observation is that, under the non-collapsing condition on the recession cone, such harmonic functions arise, up to normalization, as limits of the first  eigenfunctions along an exhaustion of the domain by bounded convex domains. Our power concavity estimates on bounded convex domains then carry over to these harmonic functions by passing to the limit.

\subsection{AI Disclosure}
The authors used publicly available generative AI models such as Claude Fable 5.2 and Chat GPT 6.2 in the process of writing this article. The authors independently verified the mathematical content and take full responsibility for it. 
\section{The inverse-Hessian estimate}\label{s:inverse}

We first take $\Omega$ smooth and uniformly convex. Let us fix some notation
\[
 L=\Delta-2g\cdot\nabla,\qquad s=|g|^2,
\]
where $g=\nabla\varphi=-\nabla\log u$.
The one-point limit of the Andrews--Clutterbuck estimate~\cite[Theorem~1.5]{AC} and the classical gradient estimate for the normalized ground state (see \cite[Corollary~5.1]{Sperb} or \cite[Lemma~4]{CF}) give
\begin{equation}\label{e:inputs}
 H\ge \frac{\pi^2}{D^2}\, I,\qquad |\nabla u|^2\le\lambda(1-u^2).
\end{equation}
 In particular,
\begin{equation}\label{e:interior}
 Q\le \frac{D^2s}{\pi^2}\le\frac{\lambda D^2}{\pi^2}(u^{-2}-1).
\end{equation}
At the unique maximum $x_*$ of $u$, $g(x_*)=0$ and $\tr H(x_*)=\lambda$, so we get the well-known first eigenvalue eatimate
 \begin{align}
    \label{ineq: lambda h} \lambda \ge \frac{n\pi^2}{D^2}.
\end{align}
\begin{lemma}\label{l:diff}
Let $v=H^{-1}g$, and put \[A=H-D_vH,\] where $D_vH$ is the directional derivative of the matrix field $H$ at the point in question. Then
\begin{align}
 LQ&=2\tr(AH^{-1}A)-2s,\qquad \tr A=\lambda-s,\label{e:LQ}\\
 LQ&\ge 2\frac{(\lambda-s)^2}{\lambda+s}-2s
       =2\lambda\frac{\lambda-3s}{\lambda+s}\ge-6\lambda.\label{e:rough}
\end{align}
\end{lemma}

\begin{proof}
The equation for $\varphi$ reads $\Delta\varphi=\lambda+s$. Direct computation gives \[Lg=0,\] as well as \[LH=2H^2,\] componentwise. Differentiate $Hv=g$ and $Q=g^Tv$ to obtain
\[
 \partial_k v=H^{-1}\bigl(\partial_k g-(\partial_kH)v\bigr),\qquad
 \partial_k Q=2v^T\partial_k g-v^T(\partial_kH)v .
\]
A second differentiation, including the drift, gives
\[
 LQ=2v^TLg-v^T(LH)v
 +2\sum_k\bigl(\partial_k g-(\partial_k H)v\bigr)^T
 H^{-1}\bigl(\partial_k g-(\partial_k H)v\bigr).
\]
The vectors in the sum are the columns of $A$, by symmetry of the third derivatives of $\varphi$. Moreover,
\[\tr(D_vH)=v\cdot\nabla(\lambda+s)=2v^THg=2s.\]
This proves \eqref{e:LQ}. The Hilbert--Schmidt Cauchy--Schwarz inequality gives
\[(\tr A)^2\le\tr(H)\tr(AH^{-1}A).\] Now since \[\tr H=\lambda+s,\] which yields \eqref{e:rough}.
\end{proof}

\begin{lemma}\label{l:boundary}
If $\partial\Omega$ is smooth and its principal curvatures are positive, then $Q(x)\to1$ uniformly as $x\to\partial\Omega$.
\end{lemma}

\begin{proof}
By the Hopf lemma and compactness, $m=|\nabla u|$ has a positive lower bound in a boundary collar. Use an orthonormal frame whose last vector is $\nabla u/m$ and whose first $n-1$ vectors are tangent to the level set of $u$. In this frame write
\[
 -\Hess u=\begin{pmatrix}T&b\\ b^T&d\end{pmatrix}.
\]
At the boundary $T$ is $m$ times the second fundamental form with the sign convention that it is positive on a sphere. Consequently $T\ge cI$ throughout a sufficiently thin collar, and $b,d$ are bounded there. Since \[H=u^{-2}\nabla u\otimes\nabla u-u^{-1}\Hess u,\] its tangential block is $T/u$. The Schur complement of that block is
\[
 \frac{m^2}{u^2}+\frac{d-b^TT^{-1}b}{u}.
\]
As $g=-\nabla u/u$ is normal to the level set, this yields
\[
 Q=\frac{m^2}{m^2+u(d-b^TT^{-1}b)}=1+O(u).
\]
The bounds are uniform on the collar of each fixed domain. In dimension one the same computation has only the normal block.
\end{proof}

We have the following improved version of ~\eqref{e:interior},
\begin{prop}\label{p:interior}
On $\Omega$,
\begin{equation}\label{e:Qphi}
 Q\le2\varphi+3\left(\frac{\lambda D^2}{\pi^2}-1\right).
\end{equation}
\end{prop}

\begin{proof}
By Lemma~\ref{l:boundary}, $Q$ is bounded on $\Omega$, while $\varphi\to+\infty$ at $\partial\Omega$. Hence $Q-2\varphi$ attains its maximum at an interior point $x_0$, where $L(Q-2\varphi)\le0$. If $g(x_0)=0$, then $Q(x_0)=0$ and the maximum is $-2\varphi(x_0)\le0$, which is enough by \eqref{ineq: lambda h}. So assume $g(x_0)\neq0$. All quantities below are evaluated at $x_0$.

By the formula for $\partial_kQ$ in the proof of Lemma~\ref{l:diff}, $\nabla Q=2g-(D_vH)v$. At $x_0$ we have $\nabla Q=2\nabla\varphi=2g$, so $(D_vH)v=0$, that is, $Av=Hv$. Set
\[
 B=H^{-1/2}AH^{-1/2},\qquad e_1=\frac{H^{1/2}v}{\sqrt Q}.
\]
Then $|e_1|^2=v^THv/Q=1$ and $Be_1=H^{-1/2}Av/\sqrt Q=e_1$. Complete $e_1$ to an orthonormal eigenbasis $e_1,\dots,e_n$ of $B$ with eigenvalues $\mu_1=1,\mu_2,\dots,\mu_n$, and put $d_i=e_i^THe_i>0$. By \eqref{e:inputs},
\[
 d_1=\frac{v^TH^2v}{Q}=\frac{|g|^2}{Q}\ge\frac{\pi^2}{D^2}.
\]
Now \eqref{e:LQ}  and $L(Q-2\varphi)\le0$ give
\begin{align*}
 \sum_i d_i&=\tr H=\lambda+|g|^2,\\
 \sum_i d_i\mu_i&=\tr(HB)=\tr A=\lambda-|g|^2,\\
 \sum_i d_i\mu_i^2&=\tr(HB^2)=\tr(AH^{-1}A)=\lambda+\tfrac12\,L(Q-2\varphi)\le\lambda .
\end{align*}
We remove the terms with $i=1$ and apply the Cauchy--Schwarz inequality with weights $d_i$ to the remaining ones:
\begin{align*}
 \bigl(\lambda-|g|^2-d_1\bigr)^2
   &=\Bigl(\sum_{i\ge2}d_i\mu_i\Bigr)^2
    \le\Bigl(\sum_{i\ge2}d_i\Bigr)\Bigl(\sum_{i\ge2}d_i\mu_i^2\Bigr)\\
   &\le\bigl(\lambda+|g|^2-d_1\bigr)\bigl(\lambda-d_1\bigr).
\end{align*}
After expanding, this reduces to $|g|^4\le3|g|^2(\lambda-d_1)$. Dividing by $|g|^2d_1>0$ and using $d_1\ge\pi^2/D^2$, we get
\[
 Q=\frac{|g|^2}{d_1}\le3\left(\frac{\lambda}{d_1}-1\right)\le3\left(\frac{\lambda D^2}{\pi^2}-1\right).
\]
Since $\varphi\ge0$, the maximum of $Q-2\varphi$ is at most this value, which proves \eqref{e:Qphi}.
\end{proof}

\begin{proof}[Proof of Theorem~\ref{t:main}]
Set $a=e^{-(n+1)/2}$ and \[F=Q-3\lambda|x-x_*|^2.\] Since $\varphi(x_*)=0$, convexity gives for $x \in \Omega$ \[g(x)\cdot(x-x_*)\ge\varphi(x).\] Thus
\[
 L(-|x-x_*|^2)=-2n+4g(x)\cdot(x-x_*)\ge4\varphi-2n.
\]
Further, by the choice of $a$, we have 
\begin{align}\label{ineq: varphi}
    4\varphi-2n>2\quad \text{on } \{0<u<a\}.
\end{align}
 Thus, combining \eqref{ineq: varphi} with Lemma~\ref{l:diff} \eqref{e:rough} gives \begin{align}
     LF\ge0 \quad \text{on } \{0<u<a\}.
 \end{align} Apply the weak maximum principle on $\{\delta<u<a\}$, and let $\delta \to 0^+$. On $\{u=\delta\}$, Lemma~\ref{l:boundary} gives \[\limsup_{\delta\to0^+}\sup_{\{u=\delta\}}F\le1 .\]

On $\{u=a\},$ we get from Proposition \ref{p:interior}
\begin{align}\label{e:bound2onF}
 \sup_{\{u=a\}}F&\le4\,\frac{\lambda D^2}{\pi^2}
\end{align}
Indeed, note that on $\{u\ge a\}$, Proposition~\ref{p:interior} gives
\begin{equation}\label{e:away}
 Q\le2\varphi+3\left(\frac{\lambda D^2}{\pi^2}-1\right)
  \le n-2+3\,\frac{\lambda D^2}{\pi^2}
  \le4\,\frac{\lambda D^2}{\pi^2},
\end{equation}
where the last step uses $\lambda\ge n\pi^2/D^2$ from \eqref{ineq: lambda h}.

By \eqref{ineq: lambda h}, the bound \eqref{e:bound2onF} is at least $4n>1$. Hence, after applying the maximum principle on $\{\delta<u<a\}$ and letting $\delta \to 0^+$, we find that \[F\le4\frac{\lambda D^2}{\pi^2}\quad \text{on } \quad\{u<a\}.\] Since $|x-x_*|\le D$, we get that
\begin{align}
    \label{e: not away} Q\le3\lambda D^2+4\,\frac{\lambda D^2}{\pi^2}=\frac{\lambda D^2}{c_0}
 \qquad\text{on }\{u<a\}.
\end{align}

Hence putting \eqref{e:away} and \eqref{e: not away} together we obtain that in all of $\Omega:$\begin{align}
    \label{ineq: final} Q\le\frac{\lambda D^2}{c_0}.
\end{align}

Finally, for $p>0$ one has
\[\Hess(u^p)=-p u^p(H-p\,g\otimes g).\]
Hence $u^p$ is concave, if and only if
\begin{equation}\label{e:rank}
 H-p\,g\otimes g\ge0\quad\Longleftrightarrow\quad pQ\le1,
\end{equation}
which follows by conjugating by $H^{-1/2}$. This proves the theorem for smooth uniformly convex domains.
For general domains, the claim follows by approximation. Indeed, one can approximate and convex $\Omega$ by a sequence of smooth and strictly convex $\Omega_j$ such that \begin{align}\label{eq: convergence}
    \text{diam}(\Omega_j) \to D, \quad \lambda_1(\Omega_j) \to \lambda \quad \text{as } j\to \infty
\end{align}
and such that the eigenfunctions converge pointwisely in the interior. Since the convergence \eqref{eq: convergence} ensure that the power concavity exponent remains uniformly bounded away from $0,$ the limiting eigenfunction is also power concave with the exponent claimned in the theorem. This completes the proof.
\end{proof}

\begin{corollary}\label{c:compare}
Assume that $u$ is normalized by $\max_\Omega u=1$ and that $u^p$
is concave on $\Omega$ for some $p>0$. Then, for every
$0<\alpha\le\tfrac12$, the function
$-\bigl[-\log(\kappa u(x))\bigr]^\alpha$
is concave on $\Omega$ whenever $0<\kappa\le e^{-1/p}$.
\end{corollary}

\begin{proof}
Let $f$ and $g$ be smooth functions on an interval, with $f',g'>0$.
If
\[
  (\log f')'\le(\log g')',
\]
then $f\circ g^{-1}$ is increasing and concave. Indeed, its derivative
at $g(s)$ is $f'(s)/g'(s)$, which is positive and nonincreasing in $s$.
Consequently, concavity of $g(u)$ implies concavity of $f(u)$.

Apply this observation with $g(s)=s^p$ and
$f(s)=-[-\log(\kappa s)]^\alpha$. Writing
$L(s)=-\log(\kappa s)$, we obtain
\[
  (\log f')'(s)
    =\frac1s\left(\frac{1-\alpha}{L(s)}-1\right),
  \qquad
  (\log g')'(s)=\frac{p-1}{s}.
\]
Since $0<u\le1$, the required inequality holds throughout the range
of $u$ whenever $-\log\kappa\ge(1-\alpha)/p$. Thus, for each fixed
$\alpha$, it suffices that $\kappa\le e^{-(1-\alpha)/p}$. \end{proof}

To compare our result with those in Crasta and Fragalà \cite[Theorem~3]{CF} and \cite[Theorem~1.3]{QSW}, set $\rho=\lambda D^2/\pi^2$ and
take $p=c_0/(\lambda D^2)$. The uniform endpoint in
Corollary~\ref{c:compare} is then $e^{-(3\pi^2+4)\rho}$.
In dimension $n\ge2$, the Euclidean endpoint in
\cite[Theorem~1.2]{QSW} is
\[
  \exp\!\left[-(1-\alpha)2^{2/\alpha-1}\rho\right].
\]
Since $(1-\alpha)2^{2/\alpha-1}>3\pi^2+4$ for $0<\alpha<0.3$,
the corollary gives a larger range in this regime. At
$\alpha=\tfrac12$, both \cite[Theorem~1]{CF} and
\cite[Theorem~1.2]{QSW} give larger global ranges than the
power-concavity argument above.  Regarless to the range of $\kappa$, the positive power concavity implies global scaled
$\alpha$-log-concavity for every $0<\alpha\le\tfrac12$.
Moreover, the single range $0<\kappa\le e^{-1/p}$ works
simultaneously for all these exponents.

\section{Positive harmonic functions on unbounded convex domains}\label{s:harmonic}

Let $\Omega\subsetneq\R^n$ be an unbounded open convex domain. Its recession cone is the closed convex cone
\[
 K=\{\xi\in\R^n:x+t\xi\in\overline\Omega\text{ for all }x\in\overline\Omega,\ t\ge0\}.
\]
For any $x_0\in\Omega$, convexity gives
\[
 K=\bigcap_{R>0}R^{-1}(\overline\Omega-x_0).
\]
Indeed, a ray from one point of a closed convex set is a recession direction: taking convex combinations of points on the ray with any other point and passing to the limit proves the assertion. The rescaled sets decrease to $K$, also in the local Hausdorff sense. Thus $K$ is the tangent cone at infinity. We call $K$ non-collapsing if $\operatorname{int}_{\R^n}K\ne\varnothing$, or equivalently if $K$ is not contained in a hyperplane through the origin. Otherwise it is collapsing. For example, an open convex cone has non-collapsing recession cone, whereas a cylinder with bounded cross-section and a paraboloid have collapsing recession cones.

\begin{proof}[Proof of Theorem~\ref{t:harmonic}]Let us divide this proof into several steps. 
First suppose that $K$ is non-collapsing and choose $e,\delta$ as in the statement.

We first show that in the non-collapsing case, the positive harmonic function that vanishes on the boundary is unique, up to a multiplicative constant.

\vspace{.08in}

\textit{Step 1.} Note that by definition $\Omega+K\subset\Omega.$ Every line parallel to $e$ meets $\Omega$, since $e+h\in K$ for $h\in e^\perp$ with $|h|<\delta$. Here, we denote $e^\perp$ to be the hyperplane perpendicular to $e.$ No such line can lie entirely in $\Omega$, since otherwise $-e\in K$ and $B_\delta(0)\subset K$, implying $\Omega=\R^n$. Hence \[\Omega=\{y+te:y\in e^\perp,\ t>f(y)\},\] for a finite convex function $f$. Translating by vectors \[s e+(y-z)\in K \quad \text{whenever}\quad s>\frac{|y-z|}{\delta},\]shows that \[|f(y)-f(z)|\le \frac{|y-z|}{\delta}.\]

The scale-invariant boundary Harnack principle on global Lipschitz graph domains (see \cite[Section~6.3, Remark~6.11]{GS}) gives, for any two positive harmonic functions $u,v$ vanishing continuously on the boundary, fix an interior reference point $x_0\in\Omega$.
\[
 C^{-1}\frac{u(x_0)}{v(x_0)}\le\frac{u(x)}{v(x)}\le C\frac{u(x_0)}{v(x_0)}\qquad \text{for all }\quad x\in\Omega.
\]

Indeed, apply the boundary comparison on balls centered at a fixed boundary point with arbitrarily large radii; the constant depends only on the dimension and the Lipschitz bound. Hence denote $a$ to be the positive constant \[a=\inf_\Omega \frac{u}{v},\] and consider \[w=u-av.\] If is not identically zero, the strong maximum principle gives $w>0$, and the same comparison for $w,v$ implies \[\inf_\Omega \frac{w}{v}>0,\] a contradiction. This proves uniqueness.
\\

\textit{Step 2.} For existence and power concavity, translate coordinates so that $x_0=0\in\Omega$. Let \[\Omega_R=\Omega\cap B_R(0),\] and let $u_R$ be its positive first Dirichlet eigenfunction normalized by $u_R(0)=1$. The ball \[B_{\delta \tfrac{R}{2}}\left(\tfrac{R}{2}e\right) \subset \Omega_R,\]  so by domain monotonicity 
\[
 \lambda_R\le\frac{4\lambda_1(B_1)}{\delta^2R^2}.
\]
Hence, we get the $R-$independent upper bound\[ \lambda_R(\diam\Omega_R)^2\le\frac{16\lambda_1(B_1)}{\delta^2},\]
so that by Theorem~\ref{t:main}, we get that $u_R^p$ is concave for $p$ independent of $R$. Interior Harnack and elliptic estimates bound $|\nabla u_R(0)|$ independently of sufficiently large $R$. The supporting-plane inequality gives
\[
 u_R(x)^p\le 1+p\nabla u_R(0)\cdot x\le 1+C|x|.
\]
Interior elliptic compactness now yields a subsequence converging in $C^2_{\rm loc}(\Omega)$ to a harmonic function $u$ with $u(0)=1$ and $u>0$ on $\Omega$ by the strong maximum principle. 

We verify that the limit $u$ vanishes continuously on $\partial\Omega$.
Fix $z\in\partial\Omega$ and let $\nu$ be an inward unit normal to a
supporting hyperplane at $z$. Set
\[
G_z=\Omega\cap B_1(z),
\qquad s(x)=(x-z)\cdot\nu.
\]
Then $0\le s\le1$ on $G_z$. The preceding estimate gives $u_R\le M$
on $G_z$ for all sufficiently large $R$, with $M$ independent of $R$.
Define
\[
W(x)=M\bigl(|x-z|^2+(n+1)s(x)(1-s(x))\bigr).
\]
On $\partial\Omega\cap\overline{B_1(z)}$, we have $W\ge0=u_R$.
On $\overline{\Omega}\cap\partial B_1(z)$, we have $W\ge M\ge u_R$.
The term $s(1-s)$ is nonnegative on $G_z$ and has Laplacian $-2$.
Consequently,
\[
-\Delta W=2M\ge\lambda_Ru_R=-\Delta u_R
\]
for all sufficiently large $R$, since $\lambda_R\to0$. The maximum
principle gives $u_R\le W$ on $G_z$. Passing to the limit yields
$0\le u\le W$ there. Since $W(z)=0$, we conclude that $u$ extends
continuously by zero at $z$.

Concavity passes to the limit, and uniqueness gives the conclusion for every positive Dirichlet harmonic function.\\

\textit{Step 3.} Suppose that the recession cone $K$ is collapsing.
Let $u$ be a positive harmonic function on $\Omega$ that vanishes
continuously on $\partial\Omega$. We show that its maximum over
expanding balls grows faster than every polynomial.

Fix $x_0\in\Omega$ and write
\[
M(R)=\sup_{\Omega\cap B_R(x_0)}u.
\]
The sets $R^{-1}(\overline\Omega-x_0)$ decrease to $K$.
Since $K$ is contained in a proper linear subspace, it has Lebesgue
measure zero. Intersecting the rescaled sets with the unit ball and
using continuity of Lebesgue measure from above, we obtain
\[
\varepsilon_R
:=\frac{|\Omega\cap B_{2R}(x_0)|}{|B_R(x_0)|}
\longrightarrow 0
\qquad\text{as }R\to\infty.
\]

Extend $u$ by zero to a continuous function $\widetilde u$ on
$\R^n$. This extension is subharmonic. Indeed, on any ball, let $h$
be the harmonic function with boundary values $\widetilde u$. Then
$h\ge0$ on the ball. On the part of the ball in $\Omega$, the maximum
principle gives $h\ge u$, since the two functions agree on the
spherical boundary inside $\Omega$ and $u=0$ on $\partial\Omega$.
Thus $h\ge\widetilde u$ throughout the ball.

For $x\in\Omega\cap B_R(x_0)$, the submean inequality and the inclusion
$B_R(x)\subset B_{2R}(x_0)$ give
\[
u(x)
\le \frac{1}{|B_R(x)|}\int_{B_R(x)}\widetilde u(y)\,dy
\le \varepsilon_R M(2R).
\]
Taking the supremum over $x$ yields $M(R)\le\varepsilon_R M(2R)$.
Given any $m>0$, choose $R_m$ so large that
$\varepsilon_R\le 2^{-(m+1)}$ for $R\ge R_m$. Then
\[
M(2R)\ge 2^{m+1}M(R)\qquad (R\ge R_m).
\]
Iteration on dyadic radii and monotonicity of $M$ give
$M(R)\ge c_mR^{m+1}$ for all $R\ge R_m$, for some $c_m>0$.
In particular,
\[
\lim_{R\to\infty}\frac{M(R)}{R^m}=+\infty
\qquad\text{for every }m>0.
\]

If $u^p$ were concave for some $p>0$, its supporting plane at $x_0$
would give
\[
u(x)^p
\le u(x_0)^p+\nabla(u^p)(x_0)\cdot(x-x_0)
\le C(1+|x-x_0|).
\]
Hence $M(R)=O(R^{1/p})$ as $R\to\infty$, contradicting the growth
estimate with $m=1/p$. This proves the collapsing case.

\end{proof}

The non-collapsing condition is sufficient for uniqueness but is not necessary. For instance, on $(0,\pi)\times\R$ the two functions $\sin x\,e^{\pm y}$ are nonproportional positive Dirichlet harmonic functions, whereas on $(0,\pi)\times(0,\infty)$ the positive Dirichlet harmonic function is unique up to scaling (by conformal mapping to a half-plane). Both recession cones are collapsing. The theorem thus characterizes power concavity, not uniqueness, by the geometry at infinity.

We conclude this paper by stating the following geometric characterization without proof.

\begin{corollary}
Let $\Omega\subsetneq\mathbb R^n$ be an unbounded convex domain.
Then the following conditions are equivalent:
\begin{enumerate}
    \item The recession cone $\mathcal C_\infty(\Omega)$
    is non-collapsing.
    \item After a rotation, $\Omega$ is the epigraph of a
    globally Lipschitz convex function
    $f:\mathbb R^{n-1}\to\mathbb R$.
    \item There exists a positive harmonic function $u$ on
    $\Omega$, vanishing continuously on $\partial\Omega$,
    such that $u^p$ is concave for some $p>0$.
\end{enumerate}
Moreover, under any of these conditions, the positive
Dirichlet harmonic function is unique up to multiplication
by a positive constant.
\end{corollary}

{\bf Acknowledgment.} The authors are grateful to Professor Guofang Wei for her continued interest in and support of this project.

\bibliographystyle{plainurl}   
\bibliography{References}

\end{document}